\documentclass[11pt,reqno]{amsart}
\usepackage[T1]{fontenc}
\usepackage[utf8]{inputenc}
\usepackage{lmodern}
\usepackage{amssymb}
\usepackage{geometry}
\usepackage{microtype}
\usepackage{tikz}
\usetikzlibrary{arrows.meta}
\definecolor{walkblue}{RGB}{22,80,134}
\definecolor{walkrust}{RGB}{170,63,21}
\usepackage{cite}
\usepackage[colorlinks,linkcolor=blue,citecolor=red,urlcolor=blue]{hyperref}
\usepackage{indentfirst}
\usepackage{needspace}
\usepackage{placeins}
\theoremstyle{plain}
\newtheorem{theorem}{Theorem}[section]
\newtheorem{proposition}[theorem]{Proposition}
\newtheorem{lemma}[theorem]{Lemma}

\theoremstyle{remark}
\newtheorem{remark}[theorem]{Remark}
\newtheorem{example}[theorem]{Example}

\newcommand{\PP}{\mathbb P}
\newcommand{\EE}{\mathbb E}
\newcommand{\ZZ}{\mathbb Z}
\newcommand{\NN}{\mathbb N_{+}}
\newcommand{\FF}{\mathcal F}
\newcommand{\one}{\mathbf 1}

\title{Recurrence of vertex-reinforced random walk on $\ZZ$}
\author[Shuo Qin]{Shuo Qin}
\address[Shuo Qin]{Beijing Institute of Mathematical Sciences and Applications, and Yau Mathematical Sciences Center, Tsinghua University}
\email{qinshuo@bimsa.cn}
\date{}

\begin{document}

\begin{abstract}
We prove that vertex-reinforced random walk on $\ZZ$ with weights
$w(k)=k^\alpha$ is recurrent for $0\le\alpha<1$. This settles Volkov's
question for power weights and, together with known localization
results, identifies $\alpha=1$ as the transition from recurrence to
localization. More generally, for nondecreasing weights $w$ we prove
recurrence whenever $w(k)\le Ck^\alpha$ for some $C>0$ and $\alpha<1$ at
infinitely many $k$, or under a weaker condition permitting weights that
grow faster than every sublinear power. For each nondecreasing $w$,
either the walk is recurrent for every starting point and every bounded
sequence of initial local times giving every site positive weight, or its
range is almost surely finite for all such initial states.
\end{abstract}
\maketitle

\section{Introduction}

Vertex-reinforced random walk (VRRW) is a self-interacting random walk
introduced by Pemantle \cite{Pemantle1988} during his PhD with Diaconis. In its original, linearly
reinforced form, the walk chooses a neighboring vertex with probability
proportional to one plus the number of previous visits to that vertex.

We consider VRRW on $\ZZ$ with a nondecreasing weight function
$w:[0,\infty)\to[0,\infty)$ that is positive on $(0,\infty)$, defined as
follows. We call a sequence $a=(a_j)_{j\in\ZZ}$ of nonnegative real
numbers \emph{admissible} if $w(a_j)>0$ for all $j$. Unless otherwise
stated, we assume that the sequence of initial local times is bounded.
For $x\in\ZZ$ and an admissible $a$, let $\PP_{x,a}$ denote the law of the
\emph{vertex-reinforced random walk} $X=(X_n)_{n\ge 0}$ on $\ZZ$ with
weight function $w$ and initial local times $a$, starting at $x$. Under
$\PP_{x,a}$ we have $\PP_{x,a}(X_0=x)=1$ and, writing
$\FF_n=\sigma(X_0,\ldots,X_n)$ and
$L_n(j)=a_j+\sum_{t=0}^n\one_{\{X_t=j\}}$, on $\{X_n=i\}$ and for
$j=i\pm 1$,
\begin{equation}\label{eq:law}
 \PP_{x,a}(X_{n+1}=j\mid\FF_n)
 =\frac{w(L_n(j))}{w(L_n(i-1))+w(L_n(i+1))}.
\end{equation}
Here $L_n(j)$ is the local time at $j$ through time $n$. Admissibility
ensures that \eqref{eq:law} is
well defined. In particular, zero initial local times are allowed when $w(0)>0$. We call
the walk under $\PP_{x,a}$ \emph{recurrent} if it almost surely visits
every integer infinitely often, and say that it \emph{localizes} if its
\emph{range}, the set of sites it ever visits, is finite almost surely.

In the literature, VRRW is sometimes defined directly in terms of visit
counts, which corresponds to $a\equiv 0$ in our notation. Note that taking initial local times $a\equiv 0$ and weight function
$k\mapsto w(k+1)$ gives the same law as taking $a\equiv 1$ and
weight function $w$. Constant weights give simple
symmetric random walk, which is recurrent, whereas for linear
reinforcement, Pemantle and Volkov \cite{PemantleVolkov1999} proved almost sure
localization. A natural family interpolating between these two regimes is
$w(k)=k^\alpha$, $0<\alpha<1$ (with $a\equiv 1$). Volkov \cite{Volkov2006} proved
that the range is almost surely infinite whenever $w(k)\asymp k^\alpha$
for some $0\le\alpha<1$ where $\asymp$ means that the ratio stays between two
positive constants for all sufficiently large $k$, and asked whether the
walk is in fact recurrent in his \emph{subcritical case}, a broader class
of weights \cite[Problem 3]{Volkov2006}. For nondecreasing weights, Chen and Kozma
\cite{ChenKozma2014} and, independently, Singh \cite{Singh2014} proved recurrence for
$w(k)\asymp k^\alpha$ with $0\le\alpha<1/2$. Singh's result assumes only
monotonicity and $w(k)=o(k^\beta)$ for some $\beta<1/2$. Schapira
\cite{Schapira2012} further suggested that an upper bound $w(k)\le Ck^\alpha$ for
some $\alpha<1$, without a matching lower bound, should suffice.

\Needspace{16\baselineskip}
\subsection{Main results}\label{sec:main}

\begin{theorem}\label{thm:rec}
Suppose that
\begin{equation}\label{eq:power}
 \liminf_{k\to\infty}\frac{\log w(k)}{\log k}<1.
\end{equation}
Then, for every $x\in\ZZ$ and every admissible $a$, the walk under
$\PP_{x,a}$ is recurrent. More generally, the same conclusion holds if
for every $\beta\in(0,1)$ there are arbitrarily large integers $k$ such
that
\begin{equation}\label{eq:near}
 w(k)\le k\exp\{-(\log k)^\beta\}.
\end{equation}
\end{theorem}

Condition \eqref{eq:power} is equivalent to the existence of $C>0$ and
$\alpha<1$ such that $w(k)\le Ck^\alpha$ for infinitely many positive
integers $k$. Theorem \ref{thm:rec} therefore confirms Schapira's
suggestion for nondecreasing weights, even when the power bound holds
only along a subsequence. In particular, it establishes recurrence for
$w(k)=k^\alpha$ with $0\le\alpha<1$, completing the range left open by
\cite{ChenKozma2014,Singh2014} and answering Volkov's Problem 3 \cite{Volkov2006} for power weights.
Note that \eqref{eq:power} implies \eqref{eq:near}, since
$Ck^\alpha\le k\exp\{-(\log k)^\beta\}$ for all sufficiently large $k$
whenever $\alpha<1$ and $\beta\in(0,1)$.

Together with known localization results, Theorem \ref{thm:rec} completes
the power-law phase diagram. Let $\mathcal I$ denote the set of sites
visited infinitely often. For $w(k)=k^\alpha$ and $a\equiv 1$, almost
surely
\[
 \mathcal I=
 \begin{cases}
 \ZZ, & 0\le\alpha<1,\\
 \text{a set of five consecutive integers}, & \alpha=1,\\
 \text{a pair of adjacent integers}, & \alpha>1.
 \end{cases}
\]
The case $\alpha=1$ combines the localization theorem of Pemantle and
Volkov \cite{PemantleVolkov1999} with the five-point theorem of Tarr\`es \cite{Tarres2004}. For
$\alpha>1$, Volkov \cite{Volkov2006} proved that the walk eventually alternates
between two adjacent sites.

Our second theorem requires no growth assumption on $w$ beyond
monotonicity. An infinite range does not by itself imply recurrence,
since a nearest-neighbor walk on $\ZZ$ can be unbounded in only one
direction. We show that for nondecreasing $w$ such one-sided escape
cannot occur with positive probability, and that the recurrence--localization
behavior is independent of the initial state.

\begin{theorem}\label{thm:alternative}
For each nondecreasing $w$, exactly one of the following holds:
\begin{enumerate}
\item[\rm (i)] For every $x\in\ZZ$ and every admissible $a$, the walk is
recurrent under $\PP_{x,a}$.
\item[\rm (ii)] For every $x\in\ZZ$ and every admissible $a$, the walk
localizes almost surely under $\PP_{x,a}$.
\end{enumerate}
\end{theorem}

In particular, to prove recurrence for all initial states it suffices to
show that the range is infinite with positive probability for a single
choice of $x$ and admissible $a$. Moreover, the dichotomy depends only on
the tail of $w$ up to a positive multiplicative constant: if
$w(k)=c\widetilde w(k)$ for some $c>0$ and all integers $k\ge K$
($K\in\NN$), then under $a\equiv K$ all local times are integers at least
$K$, so the walks with weights $w$ and $\widetilde w$ have the same law
and hence fall into the same alternative of Theorem \ref{thm:alternative}.

\subsection{Related results and sharpness}\label{sec:discussion}

Volkov's \emph{subcritical case} \cite{Volkov2006} consists of weights satisfying
conditions (2.1)--(2.4) of his paper, a family containing all
$w(k)\asymp k^\alpha$ with $0\le\alpha<1$ as
well as weights without power-law asymptotics or with mild deviations
from monotonicity. Volkov counts visits from time $1$, so conditional on
his first step $X_1=z$ his walk agrees with ours for $a\equiv 0$ started
at $z$. He proved \cite[Theorem 2]{Volkov2006} that in the subcritical case the
range is almost surely infinite, and asked two questions: whether the
walk is recurrent \cite[Problem 3]{Volkov2006} and whether $\mathcal I$ can be
infinite without being all of $\ZZ$ \cite[Problem 1]{Volkov2006}. Combining his Theorem 2 with
Theorem \ref{thm:alternative} answers Problem 3 in the affirmative and
Problem 1 in the negative for all \emph{nondecreasing} weights satisfying
(2.1)--(2.4). We briefly explain why the earlier recurrence proofs for power weights
were restricted to $\alpha<1/2$. Without assuming monotonicity, Schapira
\cite{Schapira2012} proved a 0--1 law ($\mathcal I=\ZZ$ or $\mathcal I=\emptyset$
almost surely) for $w(k)\asymp k^\alpha$ with $0\le\alpha<1/2$. For $\alpha>0$, his
argument used a propagation estimate \cite[Section 4]{Schapira2012} that pushes
lower bounds on visit counts from one site to the next via an exponent
recursion whose multiplier $(1-\alpha)/\alpha$ must exceed $1$. Chen and Kozma \cite{ChenKozma2014} combined a
nonnegative supermartingale with Schapira's estimate, while Singh
\cite{Singh2014} bounded sums of edge crossings. Both approaches likewise
required $\alpha<1/2$.

Weights growing close to linearly were studied by Basdevant, Schapira and
Singh \cite{BasdevantEtAl2014}. Suppose $w(0)>0$ and $\ell(k)=k/w(k)$
is slowly varying, eventually nondecreasing and tends to infinity
(their Assumption 1.1). Let $\bar w$ be the linear interpolation of
$(w(k))_{k\ge 0}$ and set $H(x)=\int_0^x du/\bar w(u)$ and
$g=\bar w\circ H^{-1}$. Define
\[
 f_0(x)=x/2,\qquad
 f_{n+1}(x)=\int_0^x\frac{g(f_n(u))}{g(u)}\,du\qquad(n\ge 0).
\]
Then the walk is recurrent for every starting point and every admissible
$a$ if and only if each $f_n$ is unbounded. Indeed, in their notation
\cite[p. 77]{BasdevantEtAl2014},
$i_-(w)\le i_{1/2}(w)=1+\inf\{n\ge 1:f_n\text{ is bounded}\}\le i_+(w)$,
where $\inf\varnothing=\infty$ and $i_\pm(w)$ are the one-sided limits
as the initial slope tends to $1/2$. By their Theorem 1.3, the walk with
$a\equiv 0$ thus localizes if and only if some $f_n$ is bounded.
The claim follows from Theorem \ref{thm:alternative}.

For example, they proved almost sure localization
\cite[Theorem 1.3 and Proposition 1.5]{BasdevantEtAl2014} whenever
$w(k)=k\exp\{-(\log k)^{\beta_0}\}$ for some fixed $\beta_0\in(0,1)$ and
all sufficiently large $k$. Thus $w(k)=o(k)$ alone does not imply
recurrence, and \eqref{eq:near} cannot be relaxed to a single fixed
exponent $\beta_0$. On the other hand, for nondecreasing weights with
\begin{equation}\label{eq:bss}
 w(k)\sim k\exp\left\{-\frac{\log k}{\log\log k}\right\}
\end{equation}
(where $\sim$ means that the ratio tends to $1$), Basdevant, Schapira and
Singh proved under their Assumption 1.1 that the walk does not localize and conjectured that it is
recurrent while spending asymptotically all of its time on only three
sites \cite[p. 79]{BasdevantEtAl2014}. Since $(\log k)^{1-\beta}/\log\log k\to\infty$
for every $\beta\in(0,1)$, \eqref{eq:bss} satisfies \eqref{eq:near}
(whereas \eqref{eq:power} fails), so Theorem \ref{thm:rec} settles the
recurrence part of their conjecture. Condition \eqref{eq:near} is still
not necessary for recurrence, even for strictly increasing concave
weights: in Example \ref{ex:concave} we construct such a weight function
with $w(0)=0$ and $w(k)=o(k)$ for which the walk is recurrent although
$w(k)/\bigl(k\exp\{-(\log k)^\beta\}\bigr)\to\infty$ for every
$\beta\in(0,1)$.

Beyond $\ZZ$, Pemantle \cite{Pemantle1992} and Bena\"im \cite{Benaim1997} studied the matrix version of linear reinforcement, and related the evolution of the occupation proportions to a
deterministic dynamical system on finite graphs. For linearly reinforced VRRW on general graphs, Volkov \cite{Volkov2001} proved localization with positive probability on every connected loopless graph of bounded degree and almost surely on trees of bounded degree.  Bena\"im and Tarr\`es \cite{BenaimTarres2011} used the dynamical system approach to study localization near strictly stable equilibria and to extend Volkov's results on trapping subgraphs. For general weight functions $w$, Bena\"im, Raimond and
Schapira \cite{BenaimEtAl2013} proved almost sure localization on infinite graphs of bounded degree whenever $\sum_{k\ge 1}1/w(k)<\infty$. Under the same
summability condition, Cotar and Thacker \cite{CotarThacker2017}
showed for nondecreasing weights on infinite connected bipartite graphs of bounded degree that the walk almost surely eventually alternates between two adjacent vertices.

\subsection{Overview of the proof}\label{sec:strategy}

A nearest-neighbor walk on $\ZZ$ that is unbounded in both directions
visits every integer infinitely often. It can therefore fail to be
recurrent in only two ways: it may remain in a finite interval, or it may
be unbounded in only one direction. We rule out one-sided escape and
prove Theorem \ref{thm:alternative} for every nondecreasing $w$ in
Sections \ref{sec:comparison} and \ref{sec:alternative}. The growth
assumption on $w$ enters only in Section \ref{sec:visits}, where we
exclude confinement to a finite interval and prove Theorem \ref{thm:rec}.

To prove Theorem \ref{thm:alternative}, Section \ref{sec:comparison}
couples VRRWs from different starting points and with different initial
local times using an array of independent uniform random variables
$(U_{i,k})$ on $(0,1)$. On its $k$th departure from $i$, a walk steps
right if $U_{i,k}$ (or a deterministically shifted variable
$U_{i,d_i+k}$) is at most its right-step probability, and left otherwise.
Although fixed-time positions need not be ordered, comparing
edge-crossing counts shows that for $x\le y<h$ and common initial local times, if the walk started at $x$ reaches $h$, then the walk started at $y$ also reaches $h$. For constant initial local times, the events of being unbounded
above are therefore nondecreasing in $x$, have equal probability by
translation invariance, and have a union invariant under spatial shifts
of the array $(U_{i,k})$. Spatial ergodicity yields a 0--1 law, and
reflection symmetry then rules out one-sided escape
(Section \ref{sec:constant}). For general bounded admissible $a$,
translation and reflection invariance need not hold. Instead, the nonnegative
supermartingale of Chen and Kozma \cite{ChenKozma2014} shows that almost surely on
one-sided escape to $+\infty$, the first $\lceil A-a_i\rceil$ departures
from every sufficiently large site $i$ are to the left, where
$A>\sup_j a_j$ is an integer. Combining these forced left departures with
the half-line shift and single-site reduction couplings of
Section \ref{sec:comparison} rules out one-sided escape for all bounded
admissible $a$ (Section \ref{sec:one-sided}). Reflection symmetry,
invariance under finite modifications, and exit probabilities from
expanding intervals $[-m,m]$ then establish independence from the initial
state (Section \ref{sec:independence}).

It remains to exclude localization. We illustrate the argument of
Section \ref{sec:visits} for $w(k)=k^\alpha$ ($0<\alpha<1$) and
$a\equiv 1$, writing $\PP$ and $\EE$ for the law and expectation. Fix a
finite interval $I$ containing $0$, and for an integer $N\ge 2$ stop the
walk at time $\tau=\min\{\sigma,N-1\}$, where $\sigma$ is the first exit
time from $I$. For neighboring sites $i,j$ with $i\in I$, let $M$ be the
number of visits to $j$ through time $\tau$ and $D$ the number of
departures from $i$ before time $\tau$. At each such departure, both
neighboring local times are at most $N$, so when $j$ has been visited
$\ell$ times the probability of stepping to $j$ is at least
$(\ell+1)^\alpha/(2N^\alpha)$. Weighting each arrival at $j$ by
$(\ell+1)^{-\alpha}$ cancels the numerator. Summing over departures,
taking expectations, and applying Jensen's inequality gives (see Section \ref{sec:criterion} for details)
\[
 \frac{\EE D}{2N^\alpha}
 \le\EE\sum_{k=1}^M k^{-\alpha}
 \le\frac{(\EE M)^{1-\alpha}}{1-\alpha}.
\]
Thus $\EE M=o(N)$ implies $\EE D=o(N)$, and hence the expected visit
count at $i$ (at most $\EE D+1$) is also $o(N)$. Starting with $j$
immediately outside $I$ (where $M\le 1$) and stepping inward bounds the
expected visit count at every site of $I$ by $o(N)$. Since the total
number of visits to $I$ through time $\tau$ equals $N$ on
$\{\sigma=\infty\}$, Markov's inequality bounds $\PP(\sigma=\infty)$ by
a quantity tending to $0$ as $N\to\infty$, so $\PP(\sigma=\infty)=0$.

For general nondecreasing $w$, replacing $\sum_{k=1}^m k^{-\alpha}$ by
the linearly interpolated reciprocal sum $W(m)=\sum_{k=1}^m 1/w(k)$ and
setting $F_N(u)=w(N)W(u)$ yields the recurrence criterion
$\liminf_{N\to\infty}F_N^{\circ r}(1)/N=0$ for every fixed $r\ge 1$
(Proposition \ref{prop:iterate}). Under \eqref{eq:power} or
\eqref{eq:near}, an upper bound on $w(N)$ alone does not control the
ratios $w(k)/w(N)$ for $1\le k\le N$. The key is to take a large
integer $M_0$ for which \eqref{eq:near} holds (with $\beta$ close to $1$) and
choose $N\in\{1,\ldots,M_0\}$ minimizing $w(k)/k^{1-\delta}$ over
$1\le k\le M_0$, which gives $w(k)/w(N)\ge(k/N)^{1-\delta}$ for all
$1\le k\le N$. Letting $\delta\to0$ at a suitable rate relative to the resulting lower bound on $N$ then verifies the criterion in Proposition \ref{prop:iterate} and proves Theorem \ref{thm:rec}.

\section{Monotonicity and comparison couplings}\label{sec:comparison}

In this section we construct pathwise couplings comparing walks started
at different sites and with different bounded admissible (nonnegative
real) initial local times, providing the monotonicity tools used in
Section \ref{sec:alternative} to prove Theorem \ref{thm:alternative}.
Our coupling was inspired by that of Tarr\`es \cite[Section 4.2]{Tarres2004}, who compares
walks from a common starting point under different transition rules. See also
\cite[Section 4.2]{Tarres2011} and \cite[Section 3.1, Lemma 3.3]{BasdevantEtAl2014}. The
finite-path counting argument below adapts Holmes and Salisbury
\cite[proof of Corollary 3.7]{HolmesSalisbury2012}.

\subsection{Pathwise coupling and a combinatorial lemma}\label{sec:coupling-lemma}

Let $(U_{i,k} : i\in\ZZ,\, k\in\NN)$ be independent uniform random
variables on $(0,1)$. Given an integer $x$, a bounded admissible sequence
$a=(a_i)_{i\in\ZZ}$ of nonnegative real initial local times, and a
deterministic sequence $(d_i)_{i\in\ZZ}$ of nonnegative integers, we
construct a walk $Z$ started at $x$ as follows: on its $k$th departure
from a site $i$, the walk steps to $i+1$ if $U_{i,d_i+k}$ is at most the
right-step probability in \eqref{eq:law} computed from the history of $Z$
up to that departure, and to $i-1$ otherwise. Given any finite history of
$Z$, the current site $i$ and the index $k$ of the next departure from
$i$ are determined, and $U_{i,d_i+k}$ has not been used at any earlier
step. It is therefore uniform on $(0,1)$ and independent of that history,
so $Z$ has law $\PP_{x,a}$.

\begin{figure}[!htbp]
\centering
\begin{tikzpicture}[x=1.82cm,y=0.94cm,>=Stealth,
                    every node/.style={font=\small}]
  \foreach \j in {-1,0,1}{
    \draw[black!19,thin] (-.43,\j)--(5.18,\j);
    \node[left] at (-.43,\j) {$\j$};
  }
  \draw[->,black!70] (-.43,-1.33)--(-.43,1.47)
    node[above,text=black] {Site};
  \draw[->,black!70] (-.43,-1.33)--(5.48,-1.33)
    node[right,text=black] {Time};
  \foreach \t in {0,1,...,5}{
    \draw[black!70] (\t,-1.33)--++(0,-.08)
       node[below,text=black] {$\t$};
  }
  \draw[walkblue,line width=1.15pt,line join=round]
    (0,0)--(1,1)--(2,0)--(3,-1)--(4,0);
  \draw[walkrust,line width=1.15pt,dash pattern=on 5pt off 2pt,
        line join=round]
    (0,1)--(1,0)--(2,1)--(3,0)--(4,1)--(5,0);
  \foreach \pt in {(0,0),(1,1),(2,0),(3,-1)}
    \fill[walkblue] \pt circle (1.7pt);
  \foreach \pt in {(0,1),(1,0),(2,1),(3,0),(4,1)}
    \draw[walkrust,fill=white,line width=.85pt] \pt circle (1.85pt);
  \node[walkblue,above] at (1,1) {$X^0$};
  \node[walkrust,above] at (4,1) {$X^1$};
  \node[text=black] at (4.5,-0.42) {$U_{0,3}$};
  \draw[->,black!70,thin] (4.36,-0.29)--(4.08,-0.07);
  \draw[->,black!70,thin] (4.64,-0.29)--(4.92,-0.07);
  \fill[walkblue] (4,0) circle (3pt);
  \fill[walkrust] (5,0) circle (3pt);
\end{tikzpicture}
\caption{Two coupled walks with $a\equiv 1$, $d_i\equiv 0$, and $w(k)=k$,
starting at $0$ (solid) and $1$ (dashed). The large dots mark their third
visits to $0$, at times $4$ and $5$. Both walks use the shared variable
$U_{0,3}$ for their next departures.}
\label{fig:coupling}
\end{figure}
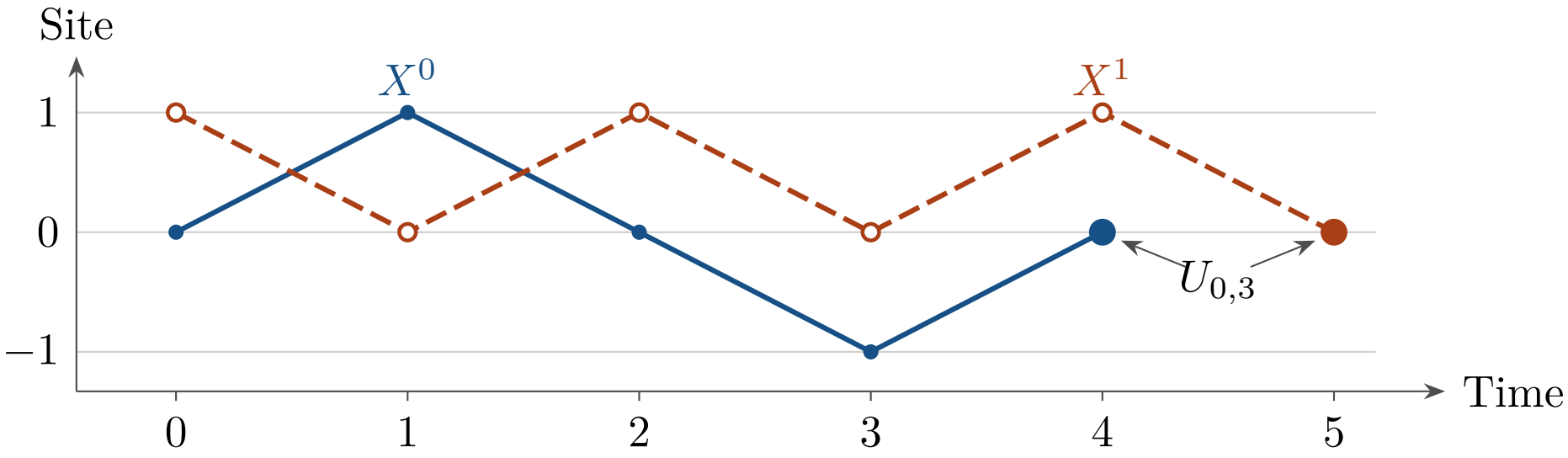

When $d_i=0$ for all $i$ and $a$ is fixed, this construction couples the
walks $X^x\sim\PP_{x,a}$ for all $x\in\ZZ$ on the same probability space.
Even for $x<y$, the positions $X^x_n$ and $X^y_n$ at a fixed time $n$
need not be ordered. In Figure \ref{fig:coupling}, $X^0_0<X^1_0$ while
$X^0_1>X^1_1$. At their second departures from $0$, the right-step
probabilities of $X^0$ and $X^1$ are $2/3$ and $3/4$, respectively, so
the two walks step in opposite directions when $2/3<U_{0,2}\le 3/4$. At
their third departures from $0$, the weights at $(-1,1)$ are $(2,2)$ for
$X^0$ and $(1,4)$ for $X^1$, giving right-step probabilities $1/2$ and
$4/5$. Any value of $U_{0,3}$ causing $X^0$ to step right therefore also
causes $X^1$ to step right. Thus comparison of coupled walks does not
rely on fixed-time ordering of positions, but on a one-way implication
for right steps at departures from each site with the same index.

To formalize this comparison, we first establish a deterministic counting
lemma for finite paths. For a finite nearest-neighbor path
$P=(P_0,P_1,\ldots,P_m)$ on $\ZZ$, write $P_*=P_m$ for its endpoint and
$n_i(P)$, $r_i(P)$, $\ell_i(P)$ for its numbers of departures from $i$ in
total, to the right, and to the left, respectively. Counting crossings of
the edge $\{i,i+1\}$ yields
\begin{equation}\label{eq:cross}
 r_i(P)-\ell_{i+1}(P)=\one_{\{P_0\le i\}}-\one_{\{P_*\le i\}}.
\end{equation}
Given two paths $P,Q$ on $\ZZ$ and nonnegative integers $(d_i)_{i\in\ZZ}$,
we call departure $d_i+k$ of $P$ from $i$ and departure $k$ of $Q$ from
$i$ ($k\ge 1$) a \emph{pair} (relative to $d_i$) whenever both departures
occur, and we set
\[
 \Delta_i:=n_i(P)-d_i-n_i(Q).
\]
The next lemma propagates the sign of $\Delta_i$ across adjacent sites.

\begin{lemma}\label{lem:count}
Let $P,Q$ be finite nearest-neighbor paths on $\ZZ$ starting at $x$ and
$y$ with $x\le y$, and let $(d_i)_{i\in\ZZ}$ be nonnegative integers with
$d_i=0$ for $i\le y$. Suppose that at every site $i$, the first $d_i$
departures of $P$ from $i$ are to the left whenever they occur, and that
in every pair a right step of $P$ implies a right step of $Q$. Then, for
every $i\in\ZZ$,
\begin{align}
 P_*>i,\quad \Delta_{i+1}\ge 0 &\ \Longrightarrow\ \Delta_i\ge 0,
 \label{eq:left}\\
 Q_*\le i,\quad \Delta_i\le 0 &\ \Longrightarrow\ \Delta_{i+1}\le 0.
 \label{eq:right}
\end{align}
Moreover, if $x\le i<y$ or $d_{i+1}>0$, the conclusions in
\eqref{eq:left} and \eqref{eq:right} are strict: $\Delta_i>0$ and
$\Delta_{i+1}<0$, respectively.
\end{lemma}

\begin{proof}
Suppose first that $\Delta_i\le 0\le\Delta_{i+1}$. Because the first
$d_i$ departures of $P$ from $i$ are to the left and
$n_i(P)-d_i\le n_i(Q)$, every right departure of $P$ from $i$ belongs to
a pair whose corresponding departure of $Q$ also steps right. Hence
$r_i(P)\le r_i(Q)$. Similarly, because $n_{i+1}(P)-d_{i+1}\ge n_{i+1}(Q)$,
every left departure of $Q$ from $i+1$ is paired with a left departure of
$P$ from $i+1$, and the first $d_{i+1}$ departures of $P$ from $i+1$ all
occur, step left, and lie outside these pairs. Hence
$\ell_{i+1}(P)\ge\ell_{i+1}(Q)+d_{i+1}$. Subtracting \eqref{eq:cross} for
$Q$ from \eqref{eq:cross} for $P$ and using $x\le y$ gives
\begin{equation}\label{eq:obstruction}
 \one_{\{P_*>i\}}-\one_{\{Q_*>i\}}+\one_{\{x\le i<y\}}
 =r_i(P)-r_i(Q)-\bigl(\ell_{i+1}(P)-\ell_{i+1}(Q)\bigr)
 \le -d_{i+1}.
\end{equation}

Replacing $P$ or $Q$ by an initial segment preserves both departure
hypotheses: retained departures keep their original departure indices,
and every pair of the resulting paths is a pair of $(P,Q)$. We call
this replacement operation \emph{shortening} below. A shortened $P$
may make fewer than $d_i$ departures from $i$, but whenever one of its
first $d_i$ departures from $i$ occurs, it belongs to the first $d_i$
departures of the original $P$ and steps left. Shortening $Q$ can only
increase each $\Delta_k$, whereas shortening $P$ can only decrease
each $\Delta_k$.

If \eqref{eq:left} fails, then $P_*>i$, $\Delta_{i+1}\ge 0$, and
$\Delta_i<0$. Consider the integer $m:=n_i(P)-d_i+1$. Since $\Delta_i<0$,
we have $m\le n_i(Q)$. Furthermore, $m\ge 1$: this is immediate if
$d_i=0$, while if $d_i>0$ then $i>y\ge x$ and hence $x<i<P_*$, so $P$
must have made at least one right departure from $i$, which forces
$n_i(P)\ge d_i+1$. Shortening $Q$ immediately before its $m$th departure
from $i$ yields paths with $\Delta_i=0\le\Delta_{i+1}$ and $P_*>i=Q_*$,
for which the left-hand side of \eqref{eq:obstruction} is at least $1$, a
contradiction.

If \eqref{eq:right} fails, then $Q_*\le i$, $\Delta_i\le 0$, and
$\Delta_{i+1}>0$. Shortening $P$ immediately before departure number
$n_{i+1}(Q)+d_{i+1}+1$ from $i+1$ (which exists since $\Delta_{i+1}>0$)
yields paths with $\Delta_i\le 0=\Delta_{i+1}$ and $P_*=i+1>i\ge Q_*$,
again contradicting \eqref{eq:obstruction}.

For the strictness assertion in \eqref{eq:left}, suppose that $P_*>i$,
$\Delta_{i+1}\ge 0$, and $\Delta_i\le 0$. Then \eqref{eq:obstruction}
applies directly to the original paths, where
$\one_{\{P_*>i\}}-\one_{\{Q_*>i\}}\ge 0$. If $x\le i<y$, the left-hand
side of \eqref{eq:obstruction} is at least $1$ while the right-hand side
is nonpositive. If $d_{i+1}>0$, the left-hand side is nonnegative while
the right-hand side is negative. Either case yields a contradiction. The
strict conclusion in \eqref{eq:right} follows by the same argument upon
assuming $Q_*\le i$, $\Delta_i\le 0$, and $\Delta_{i+1}\ge 0$.
\end{proof}

For a possibly infinite path $P=(P_0,P_1,\ldots)$ and $h\in\ZZ$, write
$T_h(P)=\inf\{n\ge 0 : P_n=h\}$ for its first hitting time of $h$, with
$\inf\varnothing=\infty$, omitting $P$ when clear from context. The next
lemma translates the one-way right-step implication into comparisons of
hitting times and site avoidance.

\begin{lemma}\label{lem:pathwise}
Let $X,Y$ be infinite nearest-neighbor paths on $\ZZ$ starting at $x$ and
$y$ with $x\le y$, and let $(d_i)_{i\in\ZZ}$ be nonnegative integers with
$d_i=0$ for $i\le y$. Suppose that at every site $i$, the first $d_i$
departures of $X$ from $i$ are to the left whenever they occur, and that
in every pair a right step of $X$ implies a right step of $Y$. Then
$T_h(Y)\le T_h(X)$ for every $h>y$, and if $X$ is unbounded above and
avoids a site $l<x$, then $Y$ is unbounded above and avoids $l$.
\end{lemma}

\begin{proof}
Fix $h>y$. If $T_h(X)=\infty$, then $T_h(Y)\le T_h(X)$ is immediate.
Suppose $T_h(X)<\infty$, and fix an arbitrary integer $0\le s<T_h(Y)$.
Let $P$ be $X$ stopped at $T_h(X)$, and let $Q$ be $Y$ stopped at time
$s$. The final step of $P$ is a right departure from $h-1$ with departure
number $n_{h-1}(P)$. Because it steps right, it lies beyond the first
$d_{h-1}$ departures of $P$ from $h-1$, so $k:=n_{h-1}(P)-d_{h-1}\ge 1$.
If $\Delta_{h-1}\le 0$, then $k\le n_{h-1}(Q)$, so this departure is
paired with departure $k$ of $Q$ from $h-1$. By hypothesis, that
departure of $Q$ also steps right, so $Y$ hits $h$ by time $s$,
contradicting $s<T_h(Y)$. Thus $\Delta_{h-1}>0$. Since $P_*=h>i$ for all
$i<h$, iterating \eqref{eq:left} downward yields $\Delta_i\ge 0$, and
hence $n_i(P)\ge n_i(Q)+d_i\ge n_i(Q)$, for all $i<h$. Neither $P$ nor
$Q$ departs from any site $i\ge h$. Summing over $i\in\ZZ$ and using
$\Delta_{h-1}>0$ gives
\[
 s=\sum_{i\in\ZZ} n_i(Q) < \sum_{i\in\ZZ} n_i(P) = T_h(X).
\]
Since $0\le s<T_h(Y)$ was arbitrary, $T_h(Y)\le T_h(X)$.

Suppose next that $Y$ hits a site $l<x$ while $X$ avoids $l$. Let $Q$ be
$Y$ stopped at $T_l(Y)$, set $M:=\max_{0\le t\le T_l(Y)} Y_t$, and let
$P$ be any finite initial segment of $X$. Neither path departs from $l$,
and $d_l=0$ because $l<x\le y$, so $\Delta_l=0$. Since $Q_*=l\le i$ for
all $i\ge l$, iterating \eqref{eq:right} upward yields $\Delta_i\le 0$
for all $i\ge l$. For every site $i>M$, we have $n_i(Q)=0$ and hence
$n_i(P)\le d_i$. Every departure of $P$ from such a site $i$ is therefore
among the first $d_i$ departures from $i$ and steps to the left. Since
$P$ is an arbitrary finite initial segment of $X$, the path $X$ never
steps right from any site above $M$ and is consequently bounded above.

Therefore, if $X$ is unbounded above and avoids $l<x$, then $Y$ must
avoid $l$. Together with $T_h(Y)\le T_h(X)$ for all $h>y$, this implies
that $Y$ is also unbounded above.
\end{proof}

\subsection{Half-line shifts and single-site reductions}\label{sec:shifts}

We now apply Lemmas \ref{lem:count} and \ref{lem:pathwise} to coupled
vertex-reinforced random walks in two settings: raising the initial local
times on a right half-line, and lowering the initial local time at a
single site by at most one.

\begin{proposition}\label{prop:shift}
Fix $x\le y$ and bounded admissible sequences $a,b$ of nonnegative real
initial local times such that $b_i=a_i$ for $i\le y$ and $b_i\ge a_i$ for
$i>y$. Set $d_i=\lceil b_i-a_i\rceil$, and couple $X\sim\PP_{x,a}$ and
$Y\sim\PP_{y,b}$ using $U_{i,k}$ on the $k$th departure of $X$ from $i$
and $U_{i,d_i+k}$ on the $k$th departure of $Y$ from $i$. On the event
that at every site $i$ the first $d_i$ departures of $X$ from $i$ are to
the left whenever they occur, a right step of $X$ implies a right step of
$Y$ in every pair. Consequently, $T_h(Y)\le T_h(X)$ for every $h>y$, and
if $X$ is unbounded above and avoids a site $l<x$, then $Y$ is unbounded
above and avoids $l$.
\end{proposition}

\begin{proof}
Work on the stated event, and suppose for contradiction that in some pair
$X$ steps right while $Y$ steps left. Choose such a pair minimizing the
sum of the two departure times, and let $P,Q$ be the initial segments of
$X,Y$ stopped immediately before those departures, at their common site
$j=P_*=Q_*$. On the stated event, the first $d_i$ departures of $P$ from each
site step left whenever they occur, and minimality gives the
right-step implication for every pair of $P$ and $Q$. Thus Lemma
\ref{lem:count} applies. Since $\Delta_j=0$, applying
\eqref{eq:left} at $i=j-1$ and \eqref{eq:right} at $i=j$ yields
\begin{equation}\label{eq:two}
 \Delta_{j-1}\ge 0,\qquad \Delta_{j+1}\le 0.
\end{equation}
Because neither $P$ nor $Q$ ends at $i\in\{j-1,j+1\}$, every visit to $i$
along $P$ or $Q$ is followed by a departure, so the difference between
the local times of $X$ and $Y$ at $i$ immediately before their paired
departures from $j$ is
\begin{equation}\label{eq:lt-diff-shift}
 \bigl(a_i+n_i(P)\bigr)-\bigl(b_i+n_i(Q)\bigr)
 =\Delta_i+(a_i+d_i-b_i),
\end{equation}
where $0\le a_i+d_i-b_i<1$ by the choice $d_i=\lceil b_i-a_i\rceil$.

At $i=j-1$, \eqref{eq:two} and $a_{j-1}+d_{j-1}-b_{j-1}\ge 0$ show that
\eqref{eq:lt-diff-shift} is nonnegative. At $i=j+1$, consider two cases.
If $d_{j+1}=0$, then $b_{j+1}=a_{j+1}$ (since $b_{j+1}\ge a_{j+1}$ and
$d_{j+1}=\lceil b_{j+1}-a_{j+1}\rceil$), so \eqref{eq:lt-diff-shift}
equals $\Delta_{j+1}\le 0$. If $d_{j+1}>0$, then the strict case of
\eqref{eq:right} at $i=j$ gives $\Delta_{j+1}<0$, and hence
$\Delta_{j+1}\le -1$ since $\Delta_{j+1}$ is an integer. Thus
\eqref{eq:lt-diff-shift} is strictly negative.

Hence $X$ has at least as much local time as $Y$ at $j-1$ and at most as
much at $j+1$. By monotonicity of $w$ in \eqref{eq:law}, the right-step
probability of $X$ at this departure from $j$ is at most that of $Y$.
Since $\Delta_j=0$, both walks use the same uniform variable
$U_{j,n_j(P)+1}=U_{j,d_j+n_j(Q)+1}$, so a right step of $X$ forces a
right step of $Y$, contradicting the choice of the pair. The remaining
conclusions follow from Lemma \ref{lem:pathwise}.
\end{proof}

When $b=a$ we have $d_i=0$ for all $i$, so the condition on the first
$d_i$ departures is vacuous and Proposition \ref{prop:shift} applies
almost surely to the coupled walks $X^x$ and $X^y$ ($x\le y$) with the
same initial local times.

Let $e_s$ denote the sequence on $\ZZ$ equal to $1$ at $s$ and $0$
elsewhere. Our second comparison treats a single-site reduction of size
at most one.

\begin{proposition}\label{prop:single}
Let $a$ be a bounded admissible sequence of nonnegative real initial
local times, fix $s\in\ZZ$ and $\theta\in(0,1]$, and suppose that
$b=a-\theta e_s$ is nonnegative and admissible. Couple walks $X$ and $Y$
using $U_{i,k}$ on the $k$th departure of each walk from $i$ (that is,
with $d_i=0$ for all $i$), taking either
\begin{enumerate}
\item[\rm (i)] $X\sim\PP_{s-1,a}$ and $Y\sim\PP_{s,b}$, or
\item[\rm (ii)] $X\sim\PP_{s,b}$ and $Y\sim\PP_{s+1,a}$.
\end{enumerate}
In both cases, a right step of $X$ implies a right step of $Y$ in every
pair. Consequently, $T_h(Y)\le T_h(X)$ for every $h>Y_0$, and if $X$ is
unbounded above and avoids a site $l<X_0$, then $Y$ is unbounded above
and avoids $l$.
\end{proposition}

\begin{proof}
Write $x=X_0$, $y=Y_0$, and let $\tilde a,\tilde b$ denote the initial
local times of $X$ and $Y$, so that $y=x+1$. Arguing as in the proof of
Proposition \ref{prop:shift} with $d_i\equiv 0$, suppose for
contradiction that some pair violates the right-step implication, choose
such a pair minimizing the sum of the two departure times, and stop $X$
and $Y$ immediately before those departures to obtain finite segments
$P,Q$ with common endpoint $j=P_*=Q_*$ and $\Delta_j=n_j(P)-n_j(Q)=0$.
Lemma \ref{lem:count} gives $\Delta_{j-1}\ge 0$ and $\Delta_{j+1}\le 0$,
and at each neighbor $i\in\{j-1,j+1\}$ the local-time difference between
$X$ and $Y$ is $\Delta_i+(\tilde a_i-\tilde b_i)$, which equals
$\Delta_i$ for $i\ne s$.

It remains to check that this difference is nonnegative at $j-1$ and
nonpositive at $j+1$ when $s\in\{j-1,j+1\}$. In case (i), $x=s-1$,
$y=s$, and $\tilde a_i-\tilde b_i=\theta\one_{\{i=s\}}$. If $j-1=s$,
then $\Delta_{j-1}+\theta>0$. If $j+1=s$, then $j=s-1$ satisfies
$x\le j<y$, so the strict case of \eqref{eq:right} at $i=j$ yields
$\Delta_s\le -1$, whence $\Delta_s+\theta\le\theta-1\le 0$. In
case (ii), $x=s$, $y=s+1$, and
$\tilde a_i-\tilde b_i=-\theta\one_{\{i=s\}}$. If $j+1=s$, then
$\Delta_{j+1}-\theta<0$. If $j-1=s$, then $j=s+1$ satisfies
$x\le j-1<y$, so the strict case of \eqref{eq:left} at $i=j-1$ yields
$\Delta_s\ge 1$, whence $\Delta_s-\theta\ge 1-\theta\ge 0$.

As in the proof of Proposition \ref{prop:shift}, monotonicity of $w$ and
the shared uniform variable $U_{j,n_j(P)+1}=U_{j,n_j(Q)+1}$ then yield a
contradiction, and Lemma \ref{lem:pathwise} gives the remaining
assertions.
\end{proof}

\section{Recurrence or localization}\label{sec:alternative}

For a path $X=(X_n)_{n\ge 0}$ on $\ZZ$, write
\[
 \mathcal U(X)=\Bigl\{\sup_{n\ge 0} X_n=\infty\Bigr\},\qquad
 \mathcal D(X)=\Bigl\{\inf_{n\ge 0} X_n=-\infty\Bigr\},
\]
and $\mathcal B(X)=\mathcal U(X)\setminus\mathcal D(X)=\{\sup_{n\ge 0} X_n=\infty,\ \inf_{n\ge 0} X_n>-\infty\}$,
omitting $X$ when clear from context. For any bounded admissible sequence
$a$ of nonnegative real initial local times, set
\[
 p_a(x)=\PP_{x,a}(\mathcal U),\qquad q_a(x)=\PP_{x,a}(\mathcal B)
 \qquad(x\in\ZZ).
\]

Two monotonicity properties follow immediately from
Section \ref{sec:comparison}. First, for each fixed $a$, both $p_a(x)$
and $q_a(x)$ are nondecreasing in $x$: for $x\le y$, applying
Proposition \ref{prop:shift} with $b=a$ ($d_i\equiv 0$) to the coupled
walks $X^x$ and $X^y$ shows that $\mathcal U(X^x)\subseteq\mathcal U(X^y)$
(via $T_h(X^y)\le T_h(X^x)$ for $h>y$) and
$\mathcal B(X^x)\subseteq\mathcal B(X^y)$ (by choosing an integer
$l<\min\{x,\inf_n X^x_n\}$ on $\mathcal B(X^x)$). Second, if
$b=a-\theta e_s$ is nonnegative and admissible for some $s\in\ZZ$ and
$\theta\in(0,1]$, then applying Proposition \ref{prop:single} in the same
way yields
\begin{equation}\label{eq:unit}
 f_a(s-1)\le f_b(s)\le f_a(s+1),\qquad f=p\ \text{or}\ q.
\end{equation}

A nearest-neighbor walk on $\ZZ$ has infinite range if and only if it
belongs to $\mathcal U\cup\mathcal D$, and visits every integer
infinitely often whenever it belongs to $\mathcal U\cap\mathcal D$. We
prove Theorem \ref{thm:alternative} in three steps: we first establish
the dichotomy for constant initial local times
(Section \ref{sec:constant}), then rule out one-sided escape by showing
that $q_a\equiv 0$ for every bounded admissible $a$
(Section \ref{sec:one-sided}), and finally prove that the probability of
infinite range is independent of both the starting point and the initial
local times (Section \ref{sec:independence}).

\subsection{Constant initial local times}\label{sec:constant}

Suppose $a$ is a constant admissible sequence, $a_i=A$ for all $i\in\ZZ$.
In the coupling of Section \ref{sec:coupling-lemma} with $d_i\equiv 0$,
the events $\mathcal U(X^x)$ are nondecreasing in $x$ by
Proposition \ref{prop:shift}, and all have the same probability by
translation invariance. Their union $\bigcup_{x\in\ZZ}\mathcal U(X^x)$
therefore has that same probability $p_a(0)$. Shifting the index $i$ of
the i.i.d.\ sequences $(U_{i,k})_{k\ge 1}$ ($i\in\ZZ$) by one shifts $x$
by one and hence leaves $\bigcup_{x\in\ZZ}\mathcal U(X^x)$ invariant. By
ergodicity of the spatial shift, this union has probability $0$ or $1$.
(For a related use of spatial ergodicity, see Collevecchio, Nguyen and
Volkov \cite[Section 4]{CollevecchioEtAl2022}.)

Thus $p_a$ is identically $0$ or identically $1$. By reflection symmetry
for constant initial local times, $\PP_{x,a}(\mathcal D)$ takes the same
constant value. If $p_a\equiv 0$, then $\PP_{x,a}(\mathcal U\cup\mathcal D)=0$,
so the walk localizes almost surely. If $p_a\equiv 1$, then
$\PP_{x,a}(\mathcal U\cap\mathcal D)=1$, so the walk is recurrent almost
surely. In either case $q_a\equiv 0$, and the dichotomy of
Theorem \ref{thm:alternative} holds for each constant admissible sequence
separately.

\subsection{Ruling out one-sided escape}\label{sec:one-sided}

We begin by recording the conditional law of the walk after a finite
history. Given a finite nearest-neighbor path
$H=\{X_0=z_0,\ldots,X_m=z_m\}$ from $z_0=x$, the shifted process
$(X_{m+n})_{n\ge 0}$ under $\PP_{x,a}(\,\cdot\mid H)$ has law
$\PP_{z_m,a+h}$, where
\begin{equation}\label{eq:restart}
 h_i=\sum_{t=0}^{m-1}\one_{\{z_t=i\}}.
\end{equation}
(The sum stops at $m-1$ because the process started at $z_m$ counts $z_m$
at time $0$.) Since $a$ is admissible, every finite nearest-neighbor
history from $x$ has positive probability under $\PP_{x,a}$, and neither
$\mathcal U$ nor $\mathcal B$ is affected by deleting a finite initial
segment.

The next lemma shows that the property $q_a\equiv 0$ is preserved under
lowering the initial local time at a single site by at most one.

\begin{lemma}\label{lem:one}
Let $a$ be a bounded admissible sequence of nonnegative real initial
local times, fix $s\in\ZZ$ and $\theta\in(0,1]$, and suppose that
$b=a-\theta e_s$ is nonnegative and admissible. If $q_a\equiv 0$, then
$q_b\equiv 0$.
\end{lemma}

\begin{proof}
Since $q_b$ is nondecreasing, it suffices to show that $q_b(x)=0$ for
every $x>s$. Fix $x>s$, and split $\PP_{x,b}(\mathcal B)$ according to
whether $T_s<\infty$ or $T_s=\infty$.

For the event $\mathcal B\cap\{T_s<\infty\}$, fix any finite
nearest-neighbor history $H=\{X_0=z_0,\ldots,X_m=z_m\}$ from $x$ up to
its first hit of $s$, and define $h$ by \eqref{eq:restart}. Because
$x>s$, the final step of $H$ is $s+1\to s$. Replacing this final step by
$s+1\to s+2$ gives a modified history $H'$ with the same $h$. Under
$\PP_{x,a}$, the event $H'$ has positive probability and the conditional
law of $(X_{m+n})_{n\ge 0}$ given $H'$ is $\PP_{s+2,a+h}$, so $q_a(x)=0$
implies $q_{a+h}(s+2)=0$. Under $\PP_{x,b}$, the conditional law of
$(X_{m+n})_{n\ge 0}$ given $H$ is $\PP_{s,b+h}$. Since
$b+h=(a+h)-\theta e_s$ is nonnegative and admissible, \eqref{eq:unit} and
monotonicity in the starting point yield
\[
 \PP_{x,b}(\mathcal B\mid H)
 =q_{b+h}(s)\le q_{a+h}(s+1)\le q_{a+h}(s+2)=0.
\]
Summing over the countably many such histories $H$ gives
$\PP_{x,b}(\mathcal B\cap\{T_s<\infty\})=0$.

For the event $\mathcal B\cap\{T_s=\infty\}$, consider a reference walk
started at $x$ that steps deterministically to $s+2$ whenever it is at
$s+1$, and otherwise follows \eqref{eq:law}. Since $x>s$, this reference
walk never visits any site at or below $s$. Its transition probabilities
therefore never depend on the local time at $s$, so its law is identical
for the initial local times $a$ and $b$. Independently at each visit $t$
of the reference walk to $s+1$, kill the walk with probability
$w(a_s)/\bigl(w(a_s)+w(L_t(s+2))\bigr)$ of stepping to $s$ when
$L_t(s)=a_s$. Stopping the walk under $\PP_{x,a}$ immediately before its
first step to $s$ has the same law as this killed reference walk, because
$L_t(s)=a_s$ prior to hitting $s$. Since $\{T_s=\infty\}$ corresponds to
surviving all visits to $s+1$ (the decreasing limit of surviving all
visits before time $n$), the conditional probability of surviving forever given
the reference path is
\[
 \prod_{t:\,X_t=s+1}
 \left(1+\frac{w(a_s)}{w(L_t(s+2))}\right)^{-1},
\]
which is therefore the density, relative to the law of the reference
walk, of $\PP_{x,a}$ restricted to $\{T_s=\infty\}$. A product
$\prod_k (1+r_k)^{-1}$ with $r_k>0$ is positive if and only if
$\sum_k r_k<\infty$, and replacing $w(a_s)$ by $w(b_s)>0$ multiplies
every $r_k$ by the positive constant $w(b_s)/w(a_s)$. Thus the
restrictions of $\PP_{x,a}$ and $\PP_{x,b}$ to $\{T_s=\infty\}$ have the
same null sets. Since $\PP_{x,a}(\mathcal B)=0$, we conclude that
$\PP_{x,b}(\mathcal B\cap\{T_s=\infty\})=0$.
\end{proof}

Repeated application of Lemma \ref{lem:one} shows that $q_c\equiv 0$
for any admissible sequence $c$ obtained from a constant admissible
sequence by decreasing finitely many entries. To extend this conclusion to reductions on an entire
right half-line, we use the following supermartingale observation,
adapted from Chen and Kozma \cite[Lemma 1 and proof of Theorem]{ChenKozma2014}.

\begin{lemma}\label{lem:resistance}
Let $a$ be a bounded admissible sequence of nonnegative real initial
local times, and let $A$ be an integer with $A>\sup_i a_i$. Then, under
$\PP_{x,a}$, almost surely on $\mathcal B$, at every sufficiently large
site $i$ the first $\lceil A-a_i\rceil$ departures from $i$ are all to
the left.
\end{lemma}

\begin{proof}
Fix an integer $l<x$, and stop the walk and its local times at $T_l(X)$.
For the stopped process, define
\[
 R_n=\sum_{i=l}^{X_n-1}\frac{1}{w(L_n(i))w(L_n(i+1))}.
\]
To see that $(R_n)_{n\ge 0}$ is a supermartingale, write
$D_n(j)=w(L_n(j-1))+w(L_n(j+1))$. On $\{X_n=j>l\}$, holding the weights
fixed prior to updating the local time at $X_{n+1}$, a right step adds
the summand indexed by $j$ and a left step removes the summand indexed by
$j-1$, so the conditional expected change is
\[
 \frac{1}{D_n(j)}\left[
  \frac{w(L_n(j+1))}{w(L_n(j))w(L_n(j+1))}
 -\frac{w(L_n(j-1))}{w(L_n(j-1))w(L_n(j))}
 \right]=0.
\]
Updating the local time at $X_{n+1}$ cannot decrease its weight by monotonicity
of $w$ and can only decrease $R_{n+1}$. On $\{X_n=l\}$ the process is
stopped and $R_{n+1}=R_n$. Since $R_n\ge 0$ and only finitely many
histories are possible by time $n$, $(R_n)_{n\ge 0}$ is an integrable
nonnegative supermartingale and therefore converges almost surely.

On $\mathcal U\cap\{T_l(X)=\infty\}$, for each $i>x$ let
$t=T_{i+1}(X)-1$. The step $i\to i+1$ at time $t$ is the first visit to
$i+1$, so $L_{t+1}(i+1)=a_{i+1}+1$ while all summands indexed by $k<i$
remain unchanged. Hence
\[
 R_{t+1}-R_t=\frac{1}{w(L_t(i))w(a_{i+1}+1)}.
\]
Since $i>x$, this step is the first right departure from $i$. If any of
the first $\lceil A-a_i\rceil$ departures from $i$ is to the right, then
this step is among them, so $L_t(i)\le a_i+\lceil A-a_i\rceil<A+1$. Since
also $a_{i+1}+1<A+1$ and $w$ is nondecreasing, we obtain
\[
 R_{t+1}-R_t\ge\frac{1}{w(A+1)^2}.
\]
Almost sure convergence of $R_n$ rules this out for all sufficiently
large $i$. Taking the countable union over integers $l<x$ of
$\mathcal U\cap\{T_l(X)=\infty\}$ covers $\mathcal B$ and completes the
proof.
\end{proof}

\begin{proposition}\label{prop:no-escape}
For every bounded admissible sequence $a$ of nonnegative real initial
local times, $q_a\equiv 0$.
\end{proposition}

\begin{proof}
Fix $x\in\ZZ$ and an integer $A>\sup_i a_i$. Consider first any sequence
$c$ satisfying $a_i\le c_i\le A$ for all $i$ and $c_i=A$ outside a finite
set. We can pass from the constant sequence $A$ to $c$ by finitely many
single-site reductions of size at most $1$ while keeping every
intermediate sequence between $c$ and $A$, hence nonnegative and
admissible. Since $q_A\equiv 0$ by Section \ref{sec:constant}, repeated
application of Lemma \ref{lem:one} gives $q_c\equiv 0$.

Now fix integers $l<x$ and $M>x$, and let $G_M$ be the event that at
every site $i\ge M$ the first $\lceil A-a_i\rceil$ departures of $X$ from
$i$, whenever they occur, are to the left. Define two auxiliary sequences
$b$ and $c$ by
\[
 b_i=\begin{cases} a_i,& i<M,\\ A,& i\ge M,\end{cases}
 \qquad
 c_i=\begin{cases} a_i,& l\le i<M,\\ A,& i\notin[l,M).\end{cases}
\]
Couple $X\sim\PP_{x,a}$ and $Y\sim\PP_{x,b}$ as in
Proposition \ref{prop:shift} with $y=x$ and $d_i=\lceil b_i-a_i\rceil$
(so $d_i=0$ for $i<M$ and $d_i=\lceil A-a_i\rceil$ for $i\ge M$). On
$G_M$, Proposition \ref{prop:shift} implies that
$X\in\mathcal U\cap\{T_l(X)=\infty\}$ forces
$Y\in\mathcal U\cap\{T_l(Y)=\infty\}$.

Moreover, because $b_i=c_i$ for all $i\ge l$, before hitting $l$ a walk
started at $x>l$ stays strictly above $l$, so its transition
probabilities never depend on the local times at sites below $l$. Hence
the laws of the walk up to $T_l$ under $\PP_{x,b}$ and $\PP_{x,c}$
coincide. On $\{T_l=\infty\}$, such a walk is bounded below, so
$\mathcal U\cap\{T_l=\infty\}\subseteq\mathcal B$. Since $c$ differs from
the constant $A$ at only finitely many sites, $q_c(x)=0$, and we obtain
\[
 \PP_{x,a}\bigl(G_M\cap\mathcal U\cap\{T_l=\infty\}\bigr)
 \le\PP_{x,b}\bigl(\mathcal U\cap\{T_l=\infty\}\bigr)
 =\PP_{x,c}\bigl(\mathcal U\cap\{T_l=\infty\}\bigr)
 \le q_c(x)=0.
\]
Taking the countable union over integers $M>x$ and $l<x$ and applying
Lemma \ref{lem:resistance} yields $q_a(x)=0$.
\end{proof}

\subsection{Independence of the initial state}\label{sec:independence}

We now complete the proof of Theorem \ref{thm:alternative}.

\begin{proof}[Proof of Theorem \ref{thm:alternative}]
Fix a bounded admissible sequence $a$ of nonnegative real initial local
times. Applying Proposition \ref{prop:no-escape} to the reflected
sequence $a^*_i=a_{-i}$ at starting point $-x$ gives
$\PP_{x,a}(\mathcal D\setminus\mathcal U)=q_{a^*}(-x)=0$. Combined with
$q_a(x)=\PP_{x,a}(\mathcal U\setminus\mathcal D)=0$, this yields
$\PP_{x,a}(\mathcal U\triangle\mathcal D)=0$. Hence $p_a(x)$ equals
$\PP_{x,a}(\mathcal D)$, the probability of infinite range
$\PP_{x,a}(\mathcal U\cup\mathcal D)$, and the probability of recurrence
$\PP_{x,a}(\mathcal U\cap\mathcal D)$. Because $\PP_{x,a}(\mathcal U)$ is
nondecreasing in $x$ while $\PP_{x,a}(\mathcal D)=p_{a^*}(-x)$ is
nonincreasing in $x$, their common value does not depend on $x$. Denote
it by $c(a)$.

We next show that $c(a)$ is invariant under finite modifications. Suppose
that two bounded admissible sequences $u$ and $v=u-\theta e_s$ differ at
a single site $s$ by $\theta\in(0,1]$. Applying \eqref{eq:unit} with
$f=p$ and using the constancy of $p_u$ and $p_v$ gives
\[
 c(u)=p_u(s-1)\le p_v(s)=c(v)\le p_u(s+1)=c(u),
\]
so $c(u)=c(v)$. Any modification between two bounded admissible sequences
that differ at only finitely many sites can be decomposed into finitely
many such steps of size at most $1$ with all intermediate values lying
between the initial and target sequences. Every intermediate sequence
remains nonnegative and admissible because $w$ is positive on
$(0,\infty)$ and $w(0)>0$ whenever an admissible sequence attains $0$.
Hence $c(a)=c(b)$ whenever $a$ and $b$ differ at only finitely many
sites.

Now let $a$ and $b$ be arbitrary bounded admissible sequences. For each
integer $m\ge 1$, define $a^{(m)}$ by $a^{(m)}_i=b_i$ for $|i|\le m+1$
and $a^{(m)}_i=a_i$ otherwise. Before exiting $[-m,m]$, a walk started at
$0$ visits only sites in $[-m,m]$, so its transition probabilities depend
only on local times at sites in $[-m-1,m+1]$ (including the two exterior
neighbors $\pm(m+1)$ when the walk is at $\pm m$). The law of the walk
up to its first exit from $[-m,m]$ is therefore the same under
$\PP_{0,a^{(m)}}$ and $\PP_{0,b}$. Finite-modification invariance gives
\[
 c(a)=c\bigl(a^{(m)}\bigr)
 \le\PP_{0,a^{(m)}}\bigl(\text{the walk leaves }[-m,m]\bigr)
 =\PP_{0,b}\bigl(\text{the walk leaves }[-m,m]\bigr).
\]
As $m\to\infty$, the exit events decrease to the event of infinite range,
whose probability under $\PP_{0,b}$ is $c(b)$. Letting $m\to\infty$ gives
$c(a)\le c(b)$, and interchanging $a$ and $b$ yields $c(a)=c(b)$.

Finally, taking $b\equiv 1$ and applying Section \ref{sec:constant} gives
$c(a)=c(1)\in\{0,1\}$ for every bounded admissible $a$. If $c(1)=1$, then
alternative (i) holds. If $c(1)=0$, then alternative (ii) holds.
\end{proof}

\begin{remark}\label{rem:bounded-necessary}
The boundedness assumption on the initial local times in
Theorem \ref{thm:alternative} cannot be dropped. Take $w(k)=k^\alpha$
with $0<\alpha<1$, and consider the admissible but unbounded sequence $a$
defined by $a_j=2^{j^2}$ for $j\ge 0$ and $a_j=1$ for $j<0$. Under
$\PP_{0,a}$, given that the walk has followed $0,1,\ldots,j$ with
$j\ge 1$, we have $L_j(j-1)=a_{j-1}+1$ and $L_j(j+1)=a_{j+1}$, so the
conditional probability of stepping to $j-1$ is
\[
 \frac{w(a_{j-1}+1)}{w(a_{j-1}+1)+w(a_{j+1})}
 \le\left(\frac{a_{j-1}+1}{a_{j+1}}\right)^\alpha
 \le 2^{\alpha(1-4j)}=:\eta_j,
\]
using $2^{(j-1)^2}+1\le 2^{(j-1)^2+1}$. Thus the step $j\to j+1$ has
conditional probability at least $1-\eta_j$ for every $j\ge 1$, while the
initial step $0\to 1$ has positive probability $p_0>0$. Since
$0<\eta_j<1$ for all $j\ge 1$ and $\sum_{j\ge 1}\eta_j<\infty$, we have
$\prod_{j\ge 1}(1-\eta_j)>0$, and the chain rule gives
\[
 \PP_{0,a}(X_n=n\text{ for all }n\ge 0)
 \ge p_0\prod_{j\ge 1}(1-\eta_j)>0.
\]
On this event the walk never returns to $0$, so alternative (i) of
Theorem \ref{thm:alternative} fails for this $a$. On the other hand, for
constant initial local times $a\equiv 1$, Theorem \ref{thm:rec} gives
recurrence, so alternative (ii) fails as well.
\end{remark}

\section{Local times in a finite interval}\label{sec:visits}

We prove recurrence via Theorem \ref{thm:alternative} by showing that
the walk started at $0$ with $a\equiv 1$ almost surely leaves every
finite interval $I\subset\ZZ$ containing $0$. Write $\PP$ and $\EE$ for
the law and expectation under $\PP_{0,a}$ with $a\equiv 1$.

Fix a finite interval $I\subset\ZZ$ containing $0$, let
$\sigma=\inf\{n\ge 0 : X_n\notin I\}$ be the first exit time from $I$,
and for an integer $N\ge 2$ set $\tau=\min\{\sigma,N-1\}$. Since
$0\in I$, we have $\sigma\ge 1$ and $\tau\ge 1$. Write
$V_n(i)=\sum_{s=0}^n\one_{\{X_s=i\}}=L_n(i)-1$ for the number of visits
to $i$ through time $n$, and define
\[
 m_N(i):=1+\EE\sum_{t=0}^{\tau-1}\one_{\{X_t=i\}}=\EE L_{\tau-1}(i)
 \qquad(i\in\ZZ).
\]
Thus $m_N(i)-1$ is the expected number of departures from $i$ before time
$\tau$, whereas the expected number of visits through time $\tau$ is
$\EE V_\tau(i)=(m_N(i)-1)+\PP(X_\tau=i)\le m_N(i)$. Because
$\tau\le N-1$ and $X_t\in I$ for all $t<\tau$, we have $1\le m_N(i)\le N$
for every $i\in\ZZ$ and $m_N(i)=1$ for $i\notin I$. On $\{\sigma=\infty\}$
we have $\tau=N-1$ and $X_t\in I$ for all $0\le t\le\tau$, so
$\sum_{i\in I}V_\tau(i)=N$. Applying Markov's inequality yields
\begin{equation}\label{eq:exit}
 \PP(\sigma=\infty)
 \le\frac{1}{N}\sum_{i\in I}\EE V_\tau(i)
 \le\frac{1}{N}\sum_{i\in I}m_N(i).
\end{equation}

\subsection{A recurrence criterion}\label{sec:criterion}

Define $W:[0,\infty)\to[0,\infty)$ by
\[
 W(0)=0,\qquad W(m)=\sum_{k=1}^m\frac{1}{w(k)}\quad(m\in\NN),
\]
extended linearly between consecutive integers. Since $w$ is
nondecreasing and positive on $(0,\infty)$, the function $W$ is strictly
increasing and concave. Note that reciprocal weight sums of this type appeared in \cite[Section 2]{Volkov2006}. The cancellation in the next lemma adapts an
argument of Tarr\`es \cite[proof of Lemma 2.1]{Tarres2004} for linear reinforcement, see also \cite[Section 2]{Tarres2011} and, for general weights, \cite[Section 3.2]{BasdevantFour2014},
while here we sum the conditional expectations up to a bounded stopping
time and use concavity.

\begin{lemma}\label{lem:neighbor}
For any neighboring sites $i,j\in\ZZ$ with $i\in I$,
\begin{equation}\label{eq:neighbor}
 m_N(i)\le 3w(N)W\bigl(m_N(j)\bigr).
\end{equation}
\end{lemma}

\begin{proof}
On $\{t<\tau,\,X_t=i\}$, the increment $W(V_{t+1}(j))-W(V_t(j))$ equals
$1/w(1+V_t(j))=1/w(L_t(j))$ if $X_{t+1}=j$ and $0$ otherwise. Multiplying
by the transition probability in \eqref{eq:law} cancels the numerator
$w(L_t(j))$, giving
\[
 \EE\bigl[W(V_{t+1}(j))-W(V_t(j))\mid\FF_t\bigr]
 =\frac{1}{w(L_t(i-1))+w(L_t(i+1))}
 \ge\frac{1}{2w(N)},
\]
since $t<\tau\le N-1$ implies $L_t(z)=1+V_t(z)\le t+2\le N$ for every
$z\in\ZZ$. On the complementary event, the increment of
$W(V_{t\wedge\tau}(j))$ is nonnegative. Because $\{t<\tau\}\in\FF_t$, it
follows that
\[
 \EE\bigl[W(V_{(t+1)\wedge\tau}(j))-W(V_{t\wedge\tau}(j))\mid\FF_t\bigr]
 \ge\frac{\one_{\{t<\tau,\,X_t=i\}}}{2w(N)}.
\]
Taking expectations and summing over $0\le t\le N-2$ telescopes the
left-hand side (as $\tau\le N-1$). Dropping $W(V_0(j))\ge 0$ and applying
Jensen's inequality together with $\EE V_\tau(j)\le m_N(j)$ gives
\[
 \frac{m_N(i)-1}{2w(N)}
 \le\EE W(V_\tau(j))-W(V_0(j))
 \le W\bigl(\EE V_\tau(j)\bigr)
 \le W\bigl(m_N(j)\bigr).
\]
Since $m_N(j)\ge 1$ and $w$ is nondecreasing,
$w(N)W(m_N(j))\ge w(N)W(1)=w(N)/w(1)\ge 1$. Therefore
$m_N(i)\le 2w(N)W(m_N(j))+1\le 3w(N)W(m_N(j))$.
\end{proof}

For each $N\ge 1$, set
\[
 F_N(u)=w(N)W(u)\qquad(u\ge 0),
\]
and let $F_N^{\circ r}$ denote the $r$-fold composition of $F_N$ with
itself. Since $F_N$ is concave and $F_N(0)=0$,
\begin{equation}\label{eq:scale}
 F_N(cu)\le cF_N(u)\qquad(c\ge 1,\ u\ge 0).
\end{equation}

\begin{proposition}\label{prop:iterate}
Suppose that for every integer $r\ge 1$,
\begin{equation}\label{eq:iterate}
 \liminf_{N\to\infty}\frac{F_N^{\circ r}(1)}{N}=0.
\end{equation}
Then the walk is recurrent for every starting point $x\in\ZZ$ and every
admissible $a$.
\end{proposition}

\begin{proof}
Fix a finite interval $I\subset\ZZ$ containing $0$, and set $r=|I|$. Any
site $i\in I$ lies at distance $s\in\{1,\ldots,r\}$ from the nearest site
outside $I$, where $m_N=1$. Since $F_N$ is increasing, iterating \eqref{eq:neighbor} and
\eqref{eq:scale} $s$ times gives
\[
 m_N(i)\le 3^s F_N^{\circ s}(1)\le 3^r F_N^{\circ r}(1),
\]
where the second inequality holds because $F_N(1)=w(N)/w(1)\ge 1$ and
$F_N$ is increasing, so the iterates $F_N^{\circ s}(1)$ are nondecreasing
in $s$. Substituting this bound into \eqref{eq:exit} yields
\[
 \PP(\sigma=\infty)\le r\,3^r\frac{F_N^{\circ r}(1)}{N}.
\]
Taking the $\liminf$ as $N\to\infty$ and applying \eqref{eq:iterate}
gives $\PP(\sigma=\infty)=0$. Taking the countable union of the events
$\{\sigma=\infty\}$ over $I=[-m,m]$ ($m\in\NN$) shows that the range is
almost surely infinite, and Theorem \ref{thm:alternative} gives
recurrence for all initial states.
\end{proof}

\subsection{Proof of Theorem \ref{thm:rec}}\label{sec:proof-rec}

To verify \eqref{eq:iterate}, we choose $N$ so that the ratios
$w(N)/w(k)$ for $1\le k\le N$ admit a uniform power bound. The next lemma
tracks the dependence on the exponent explicitly.

\begin{lemma}\label{lem:bound}
If $\delta\in(0,1)$ and
\begin{equation}\label{eq:min}
 \frac{w(N)}{N^{1-\delta}}
 =\min_{1\le k\le N}\frac{w(k)}{k^{1-\delta}},
\end{equation}
then for every integer $r\ge 1$,
\begin{equation}\label{eq:bound}
 \frac{F_N^{\circ r}(1)}{N}\le \delta^{-r}N^{-\delta^r}.
\end{equation}
\end{lemma}

\begin{proof}
For $0\le u\le N$, the linear interpolation defining $W$ gives
\[
 F_N(u)=\int_0^u\frac{w(N)}{w(\lfloor t\rfloor+1)}\,dt.
\]
For $0<t<u\le N$, the integer $k=\lfloor t\rfloor+1$ satisfies
$1\le k\le N$ and $k>t$, so \eqref{eq:min} yields
$w(N)/w(k)\le N^{1-\delta}k^{\delta-1}\le N^{1-\delta}t^{\delta-1}$.
Integrating over $(0,u)$ gives
\[
 F_N(u)\le N^{1-\delta}\int_0^u t^{\delta-1}\,dt
 =\frac{N}{\delta}\left(\frac{u}{N}\right)^\delta.
\]
Setting $u=1$ establishes \eqref{eq:bound} for $r=1$. If \eqref{eq:bound}
holds for $r$, then since $\delta^{-r}\ge 1$ and $N^{1-\delta^r}\le N$,
monotonicity of $F_N$ and \eqref{eq:scale} yield
\[
 F_N^{\circ(r+1)}(1)
 \le F_N\bigl(\delta^{-r}N^{1-\delta^r}\bigr)
 \le\delta^{-r}F_N\bigl(N^{1-\delta^r}\bigr)
 \le\delta^{-(r+1)}N^{1-\delta^{r+1}},
\]
completing the induction.
\end{proof}

\begin{proof}[Proof of Theorem \ref{thm:rec}]
Since \eqref{eq:power} implies \eqref{eq:near}, it suffices to assume
\eqref{eq:near}. Fix an integer $r\ge 1$. We now verify \eqref{eq:iterate}. Writing the right-hand side of
\eqref{eq:bound} as $\exp\{r\log(1/\delta)-\delta^r\log N\}$ shows that
we may let $\delta\to 0$ provided $\delta^r\log N$ grows faster than
$\log(1/\delta)$.

Set $\varepsilon=1/(2r+2)$, so that $1-(r+1)\varepsilon=1/2$. By
\eqref{eq:near} with $\beta=1-\varepsilon\in(0,1)$, there exist
arbitrarily large integers $M$ such that, writing $L=\log M$,
\[
 w(M)\le M\exp\bigl\{-L^{1-\varepsilon}\bigr\}.
\]
Set $\delta=\tfrac{1}{2}L^{-\varepsilon}$, so that $\delta\in(0,1)$ for
all sufficiently large $M$. Choose $N\in\{1,\ldots,M\}$ minimizing
$w(k)/k^{1-\delta}$ over $1\le k\le M$. Because $N\le M$, this $N$ also
minimizes the ratio over $1\le k\le N$, so \eqref{eq:min} and hence
Lemma \ref{lem:bound} apply.

By monotonicity of $w$ and the minimality of $N$,
\[
 \frac{w(1)}{N}
 \le\frac{w(N)}{N^{1-\delta}}
 \le\frac{w(M)}{M^{1-\delta}}
 \le\exp\bigl\{\delta L-L^{1-\varepsilon}\bigr\}
 =\exp\bigl\{-\tfrac{1}{2}L^{1-\varepsilon}\bigr\}.
\]
Since $w(1)>0$, it follows that $\log N\ge\tfrac{1}{4}L^{1-\varepsilon}$
for all sufficiently large $M$ (in particular, $N\to\infty$ as
$M\to\infty$). Consequently,
\[
 \delta^r\log N\ge 2^{-r-2}L^{1-(r+1)\varepsilon}=2^{-r-2}\sqrt{L},
 \qquad
 r\log(1/\delta)=r(\log 2+\varepsilon\log L).
\]
By \eqref{eq:bound},
\[
 \frac{F_N^{\circ r}(1)}{N}
 \le\exp\bigl\{r\log(1/\delta)-\delta^r\log N\bigr\}\longrightarrow 0
\]
as $M\to\infty$ along the chosen sequence, establishing \eqref{eq:iterate}
for every $r\ge 1$. Proposition \ref{prop:iterate} completes the proof.
\end{proof}

\subsection{An example beyond Theorem \ref{thm:rec}}\label{sec:example}

Theorem \ref{thm:rec} relies on upper bounds for $w$ at selected
integers. Proposition \ref{prop:iterate} can also establish recurrence
when $w$ grows faster than every bound of the form \eqref{eq:near} but
increases slowly over long intervals.

Suppose $w$ is concave on $[0,\infty)$ with $w(0)=0$. If integers
$1\le A<N$ satisfy $w(N)\le 2w(A)$, then concavity gives
$w(k)\ge (k/A)w(A)$ for $1\le k\le A$ and monotonicity gives
$w(k)\ge w(A)$ for $k>A$, so
\[
 \frac{w(N)}{w(k)}\le
 \begin{cases}
  2A/k,& 1\le k\le A,\\
  2,& k>A.
 \end{cases}
\]
Integrating the piecewise-constant bound
$w(N)/w(\lfloor t\rfloor+1)$ over $(0,u)$ yields
\[
 F_N(u)\le 2A\sum_{k=1}^A\frac{1}{k}+2u
 \le 2A(1+\log A)+2u\qquad(u\ge 0).
\]
Iterating this affine bound gives
\begin{equation}\label{eq:concave-iterate}
 F_N^{\circ r}(1)\le 2^r+(2^r-1)\,2A(1+\log A).
\end{equation}
Hence if $N\to\infty$ and $A(1+\log A)=o(N)$ along a sequence of pairs
$(A,N)$ with $w(N)\le 2w(A)$, then $F_N^{\circ r}(1)=o(N)$ for every
fixed $r\ge 1$, and Proposition \ref{prop:iterate} implies recurrence.

We now construct a strictly increasing concave weight function admitting
such intervals while violating \eqref{eq:near} for every $\beta\in(0,1)$,
by linearly interpolating widely spaced points on the curve
$x/\log_2 x$ (where $\log_2$ denotes the base-two logarithm).

\begin{samepage}
\begin{example}\label{ex:concave}
Let $t_1=4$ and $t_{j+1}=t_j^3$ for $j\ge 1$. Define $w$ on $[0,\infty)$
by linear interpolation through the origin and the successive points
\[
 \left(2^{t_j},\,\frac{2^{t_j}}{t_j}\right),\qquad j\ge 1.
\]
Then $w$ is strictly increasing and concave, and
\[
 \frac{k}{(\log_2 k)^3}\le w(k)\le\frac{k}{\log_2 k}
 \qquad(k\ge 16).
\]
The walk with weight function $w$ is recurrent for every starting point
and every admissible $a$.
\end{example}
\end{samepage}

\begin{proof}
The function $f(x)=x/\log_2 x$ is strictly increasing and concave on
$[16,\infty)$, with $f'(16)<1/4$, which is the slope of the segment from
$(0,0)$ to $(16,4)$. The secant slopes of $f$ between successive
interpolation points are positive and strictly decreasing, and the first
secant slope is at most $f'(16)$. Thus the slopes of consecutive linear
pieces of $w$ are positive and strictly decreasing, so $w$ is strictly
increasing and concave.

Fix $j\ge 1$, and set $t=t_j$, $A=2^t$, and $B=2^{t^3}$. The intervals
$[A,B]=[2^{t_j},2^{t_{j+1}}]$ cover $[16,\infty)$ with disjoint
interiors, and $w$ is linear on each $[A,B]$. Since $w$ is concave and
$w(0)=0$, the ratio $w(k)/k$ is nonincreasing. For $A\le k\le B$,
\[
 \frac{1}{(\log_2 k)^3}\le\frac{1}{t^3}
 =\frac{w(B)}{B}\le\frac{w(k)}{k}\le\frac{f(k)}{k}
 =\frac{1}{\log_2 k},
\]
where the last inequality holds because the chord lies below the graph of
the concave function $f$. The upper bound gives $w(k)=o(k)$, whereas the
lower bound yields, for every fixed $\beta\in(0,1)$,
\[
 \frac{w(k)}{k\exp\{-(\log k)^\beta\}}
 \ge\frac{\exp\{(\log k)^\beta\}}{(\log_2 k)^3}\longrightarrow\infty
 \qquad(k\to\infty).
\]

To verify the concave recurrence criterion above, note that because
$w(k)/k$ is nonincreasing, the slope of $w$ on $[A,B]$ is at most
$w(B)/B=1/t^3$. Since $t\ge 4$, the integer $N=At^2$ satisfies $A<N<B$
(as $t^2<2^{t^3-t}$), and $w(A)=A/t$ gives
\[
 w(N)\le w(A)+\frac{N-A}{t^3}
 =w(A)+\frac{A(t^2-1)}{t^3}
 <w(A)+\frac{A}{t}=2w(A).
\]
Moreover, $A(1+\log A)/N=(1+t\log 2)/t^2\to 0$ as $j\to\infty$.
Proposition \ref{prop:iterate} via \eqref{eq:concave-iterate} therefore
gives recurrence.
\end{proof}

\section*{Acknowledgments}
The core ideas of the recurrence proof for $a\equiv1$ and
$w(k)=k^\alpha$ with $\alpha\in(0,1)$ originated with the author and
are outlined in Section \ref{sec:strategy}. The author used generative AI to assist with generalizing the
weight functions and initial local times in Theorems \ref{thm:rec} and
\ref{thm:alternative}, constructing Example \ref{ex:concave}, and
drafting and revising the manuscript. The author takes full
responsibility for the contents of this work. 

The author is supported by the China Postdoctoral Science Foundation under Grant Numbers 2025M773086 and 2026T190815, and National Natural Science Foundation of China under Grant Number 12271284.

\bibliographystyle{plain}
\bibliography{VRRW_recurrence}

\end{document}